\documentclass[11pt,a4paper]{article}
\usepackage[T1]{fontenc}
\usepackage{lmodern,microtype,amsmath,amssymb,amsthm,mathtools}
\usepackage[margin=26mm]{geometry}
\usepackage{enumitem,booktabs,tikz,placeins,float}
\usetikzlibrary{arrows.meta,positioning,calc,decorations.pathreplacing}
\definecolor{low}{HTML}{354F62}
\definecolor{mid}{HTML}{8CA4AD}
\definecolor{high}{HTML}{B5A58A}
\tikzset{maparrow/.style={-{Stealth[length=2.2mm]},thick}, outline/.style={draw=black!65,line width=.7pt}}
\usepackage[hidelinks]{hyperref}
\hypersetup{pdftitle={Finite-Cover Obstructions to Graph Approximation},pdfauthor={Abdulla Buklla}}
\newtheorem{theorem}{Theorem}[section]
\newtheorem{proposition}[theorem]{Proposition}
\newtheorem{lemma}[theorem]{Lemma}
\newtheorem{corollary}[theorem]{Corollary}
\theoremstyle{definition}\newtheorem{definition}[theorem]{Definition}
\newtheorem{example}[theorem]{Example}
\theoremstyle{remark}\newtheorem{remark}[theorem]{Remark}
\newcommand{\id}{\operatorname{id}}
\newcommand{\St}{\operatorname{St}}
\newcommand{\Z}{\mathbb Z}
\newcommand{\R}{\mathbb R}

\newcommand{\dist}{\operatorname{dist}}

\newcommand{\Fix}{\operatorname{Fix}}

\title{Finite-Cover Obstructions to Graph Approximation}
\author{Abdulla Buklla\\[4pt]
\small University of Tetova\\
\small Faculty of Natural Sciences and Mathematics\\
\small Str. Ilinden, nn. 1200, Republic of North Macedonia\\
\small \href{mailto:abdulla.buklla@unite.edu.mk}{\texttt{abdulla.buklla@unite.edu.mk}}}
\date{}
\begin{document}
\maketitle
\begin{abstract}
Andres and G\'orniewicz asked whether acyclic multivalued maps on compact ANRs are approximable. We give a negative answer: an upper semicontinuous integrally acyclic map between three-dimensional compact polyhedral absolute retracts has exactly one nonsingleton value and admits no arbitrarily fine continuous graph approximations. The construction collapses the base of a cone. Its inverse is graph-approximable exactly when the collapsed fiber is contractible, and one finite open cover detects the obstruction. We extend the criterion to exceptional fibers and mapping cylinders, and obtain self-map and ball examples with a unique fixed point.
\end{abstract}

\section{Introduction}
Approximating a multivalued map by continuous single-valued maps is a basic problem in multivalued analysis. Here approximation is understood in terms of graphs: the graph of the single-valued map must lie close to that of the multivalued map. Such approximations allow methods from ordinary fixed point theory to be applied to multivalued maps and play an important role in the construction of fixed point indices and degree theories \cite{Krysz,AG}.

Positive approximation results are available for several classes of maps whose values satisfy suitable topological conditions. These include contractible-valued and $R_\delta$-valued maps under the corresponding ANR hypotheses; see McLennan \cite{McLennan}, Ben-El-Mechaiekh \cite{BenEl}, Kryszewski \cite{Krysz}, and Latif and Ben-El-Mechaiekh \cite{Latif}. A natural question is whether acyclicity of the values is sufficient. Acyclicity is weaker than contractibility, but it is already enough for important homological methods in multivalued fixed point theory \cite{Krysz}.

Kryszewski noted in 1994 that it was unclear whether every map with acyclic values admits single-valued approximations \cite[p.~5]{Krysz}. Andres and G\'orniewicz later asked explicitly whether acyclic mappings defined on compact ANR-spaces are approximable \cite[p.~4, Open Problem~1]{AG}. They use rational \v Cech acyclicity and require both arbitrarily fine graph approximations and a controlled homotopy property \cite[p.~3, Definition~3.2]{AG}.

In this paper we give a negative answer to Open Problem~1 of Andres and G\'orniewicz and to the earlier question raised by Kryszewski in 1994. Our counterexample admits no arbitrarily fine continuous graph approximations, so it settles the existence question in Kryszewski's graph-approximation framework as well as the stronger approximability question of Andres and G\'orniewicz. Its values are integrally acyclic finite polyhedra, hence also rationally \v Cech acyclic. The example has three-dimensional compact polyhedral absolute retracts as its domain and range, and only one value is nonsingleton. Its graph is itself a compact polyhedral absolute retract. Thus nonapproximability persists even when the surrounding spaces and the graph are contractible.

\begin{figure}[!htbp]
\centering
\begin{tikzpicture}[x=1cm,y=1cm,font=\small]
% Both silhouettes use exactly the same height-to-color scale.
\path[shade,bottom color=low,middle color=mid,top color=high,shading angle=0,opacity=.8]
(0,0)--(-1.45,3.8)--(1.45,3.8)--cycle;
\draw[outline] (-1.45,3.8)--(0,0)--(1.45,3.8);
\draw[high!70!black,thick] (0,3.8) ellipse (1.45 and .22);
\path[shade,bottom color=low,middle color=mid,top color=high,opacity=.8]
(6,0)--(4.55,1.9)--(6,3.8)--(7.45,1.9)--cycle;
\draw[outline] (6,0)--(4.55,1.9)--(6,3.8)--(7.45,1.9)--cycle;
\foreach \t in {.25,.5,.75}{
\pgfmathsetmacro{\yy}{3.8*\t}
\pgfmathsetmacro{\rr}{1.45*\t}
\pgfmathsetmacro{\ss}{2.9*min(\t,1-\t)}
\draw[black!45,densely dashed] (-\rr,\yy)--(\rr,\yy);
\draw[black!45,densely dashed] ({6-\ss},\yy)--({6+\ss},\yy);
}
\draw[maparrow,mid!65!black] (.8,1.9)--node[above,fill=white,inner sep=3pt]{$[a,t]\mapsto[a,t]$}(4.45,1.9);
\draw[maparrow,high!75!black] (1.6,3.8)--node[above]{$A\times\{1\}\mapsto s_+$}(5.8,3.8);
\draw[maparrow,low] (.2,0)--node[below]{$v_-\mapsto s_-$}(5.8,0);
\fill[low] (0,0) circle(2pt) (6,0) circle(2pt);
\fill[high!80!black] (6,3.8) circle(2.5pt);
\node[above] at (0,4.18) {$C A$}; \node[above] at (6,4.18) {$\Sigma A$};
\node[left] at (-1.5,3.8) {$A$};
\node[right] at (6.12,3.8) {$s_+$};
\node[right] at (7.45,1.9) {$j(A)$};
\node[left] at (-.15,0) {$v_-$};\node[right] at (6.1,0) {$s_-$};
\path[shade,bottom color=low,middle color=mid,top color=high] (-2.55,0) rectangle(-2.35,3.8);
\foreach \y/\lab in {0/0,1.9/{1/2},3.8/1}{\node[left] at(-2.6,\y){$\lab$};}
\node[above] at(-2.45,4.05){$t$};
\node at(3,-.85){$q_A^{-1}(s_+)\cong A,\qquad q_A^{-1}([a,t])=\{[a,t]\}\quad(0<t<1).$};
\end{tikzpicture}
\caption{Cone-collapse map $q_A$. Height is preserved. The base $A\times\{1\}$ collapses to the north pole $s_+$; all other fibers are singletons. Horizontal sections schematically represent copies of $A$.}
\label{fig:collapse}
\end{figure}
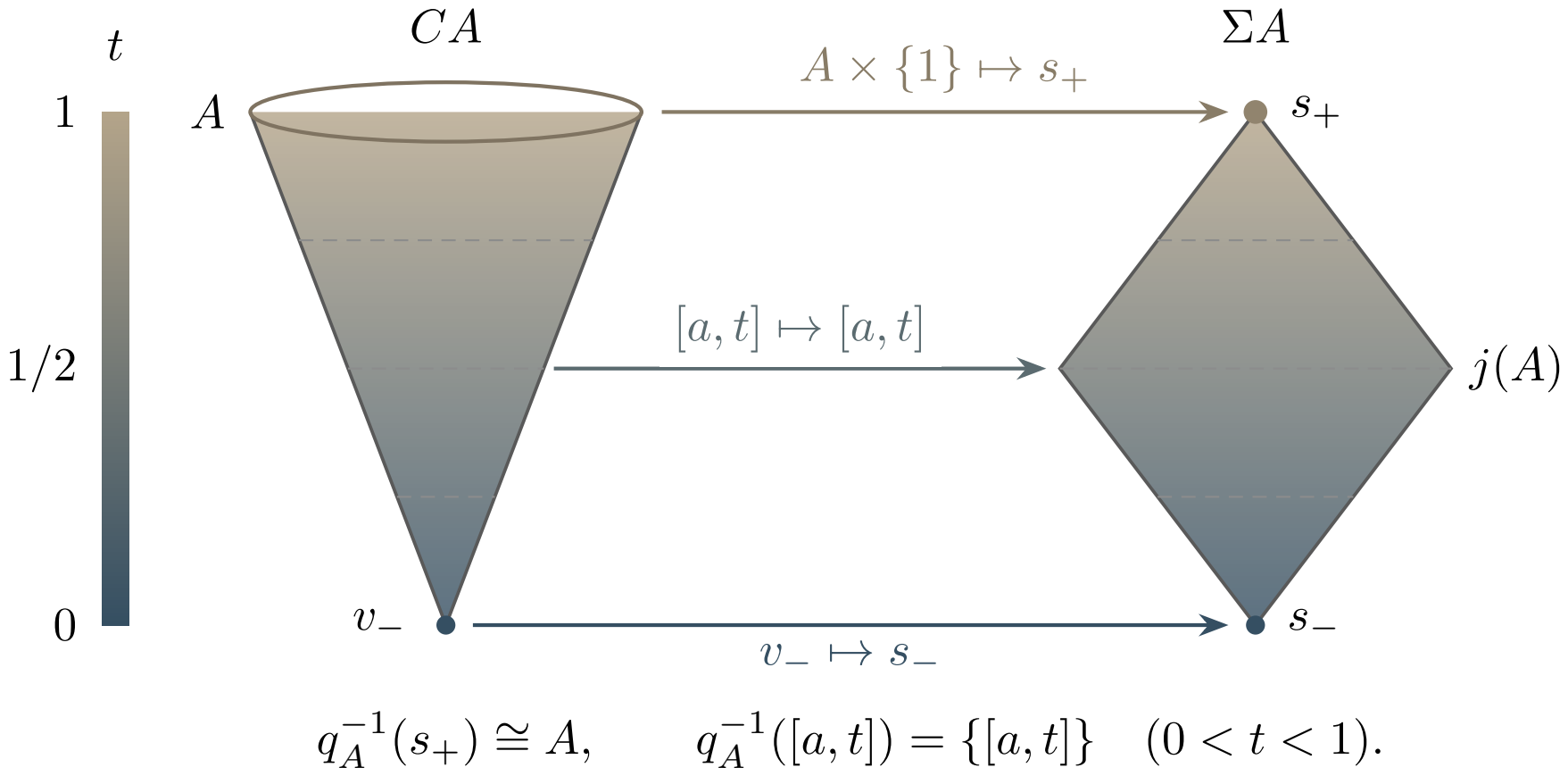

The construction starts with the map $q_A:CA\to\Sigma A$ that collapses the base of a cone to a point; see Figure~\ref{fig:collapse}. We prove that its inverse multivalued map is graph-approximable exactly when $A$ is contractible. The obstruction can be detected by a single finite open cover. A related projection argument appears in the proof of Karimov and Repov\v{s} \cite[Proposition~3.1]{KarimovRepovs}. We also relate graph approximation of inverse multivalued maps to approximate right invertibility, studied in \cite{Boxer,CIR}.

We extend the obstruction to maps with an exceptional fiber and obtain criteria for collared fibers and mapping cylinders. Further examples are self-maps with a unique fixed point, including a self-map of a ball.

Section~2 introduces cover approximations and approximate right inverses. Section~3 proves the cone criterion, and Section~4 treats exceptional fibers. Sections~5--6 give the acyclic examples and self-maps.

\medskip
\noindent\textbf{Main Theorem.} Let $A$ be a nonempty compact metric ANR, and let
\[
 q_A:CA\longrightarrow\Sigma A
\]
collapse the base $A\times\{1\}$ of the cone to the north suspension point. Then
\[
 q_A^{-1}\text{ is graph-approximable}\quad\Longleftrightarrow\quad
 A\text{ is contractible}.
\]
A single finite open cover of $\Sigma A$ detects nonapproximability when $A$ is noncontractible. If $A$ is an integrally acyclic noncontractible finite polyhedron, the inverse map $q_A^{-1}:\Sigma A\multimap CA$ is upper semicontinuous with integrally acyclic values, while its domain, range, and graph are compact polyhedral absolute retracts. A two-dimensional such $A$ gives three-dimensional examples with one nonsingleton value. The criterion is proved in Section~3; the acyclic examples in Section~5.

\section{Cover approximations and approximate right inverses}
All spaces in the main constructions are compact metrizable. A polyhedron means the realization of a finite simplicial complex. All covers are open and finite unless otherwise stated. Maps are continuous; a multivalued map is written $F:B\multimap E$ and has nonempty compact values.

For later reference, $\mathcal U$ and $\mathcal V$ denote covers of the base and range in a graph approximation; $\mathcal A=\{A_i\}$ denotes a homotopy-controlling cover of $A$; $\mathcal W_A$ is the finite obstructing cover of $\Sigma A$. For a general surjection $p:E\to B$, we write $\mathcal W$ for a cover of $B$.

Two maps $u,v:Z\to B$ are \emph{$\mathcal U$-close} if, for each $z$, their values belong to a common member of $\mathcal U$. A cover $\mathcal U$ star-refines $\mathcal W$ if, for every $U\in\mathcal U$, the union of members of $\mathcal U$ meeting $U$ is contained in a member of $\mathcal W$. Compact metric spaces admit finite open star-refinements.

\begin{definition}\label{def:approx}
For covers $\mathcal U$ of $B$ and $\mathcal V$ of $E$, a map $s:B\to E$ is a \emph{$(\mathcal U,\mathcal V)$-approximation} of $F$ if, for every $b\in B$, there are $b'\in B$ and $e'\in F(b')$ such that $b,b'$ belong to a common member of $\mathcal U$ and $s(b),e'$ belong to a common member of $\mathcal V$.

The map $F$ is \emph{graph-approximable} if such a map exists for every pair of covers.
\end{definition}

On compact metric spaces, this is equivalent to requiring, for each $\varepsilon>0$, a continuous $s$ with
\[
 \Gamma_s\subset N_\varepsilon(\Gamma_F)
\]
in the maximum product metric. This is the $\varepsilon$-graph approximation used by Kryszewski \cite[Chapter~V, Section~1]{Krysz}. The equivalence follows by choosing ball covers in one direction and Lebesgue numbers in the other. Failure of graph-approximability therefore also rules out the stronger approximation property in \cite[Definition~3.2]{AG}.

\begin{figure}[!htbp]
\centering
\begin{tikzpicture}[font=\small]
\node (b) at (0,0) {$B$};
\node (e) at (4,0) {$E$};
\node (b2) at (4,-1.5) {$B$};
\draw[maparrow] (b)--node[above]{$s$}(e);
\draw[maparrow] (e)--node[right]{$p$}(b2);
\draw[maparrow] (b)--node[below,sloped]{$\id_B$}(b2);
\node at (2.55,-.55) {$\mathcal W$-close};
\end{tikzpicture}
\caption{Approximate right inverse. The maps $p\circ s$ and $\id_B$ are $\mathcal W$-close.}
\label{fig:rightinverse}
\end{figure}
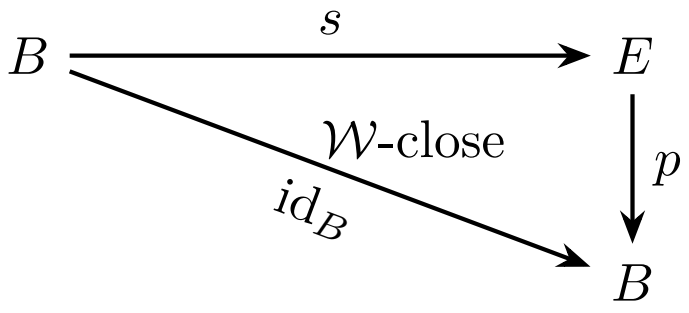

\begin{proposition}\label{prop:right}
Let $p:E\to B$ be a continuous surjection between compact metric spaces, and let $F_p(b)=p^{-1}(b)$. The following are equivalent:
\begin{enumerate}[label=\textup{(\roman*)}]
\item $F_p$ is graph-approximable;
\item for every finite open cover $\mathcal W$ of $B$, there is a map $s:B\to E$ such that $ps$ and $\id_B$ are $\mathcal W$-close.
\end{enumerate}
\end{proposition}
\begin{proof}
Assume (i). Choose a finite open star-refinement $\mathcal U$ of $\mathcal W$ and set $\mathcal V=\{p^{-1}(U):U\in\mathcal U\}$, omitting empty members. Let $s$ be a $(\mathcal U,\mathcal V)$-approximation. For $b\in B$, choose $b',e'$ as in Definition~\ref{def:approx}. For some $U_1,U_2\in\mathcal U$,
\[
 b,b'\in U_1,\qquad ps(b),p(e')=b'\in U_2.
\]
Since $U_1\cap U_2\ne\varnothing$, the points $b,ps(b)$ lie in $\St(U_1,\mathcal U)$ and hence in one member of $\mathcal W$.

Conversely, given $\mathcal U,\mathcal V$, use (ii) with $\mathcal W=\mathcal U$. For each $b$, put $b'=ps(b)$ and $e'=s(b)$. Then $e'\in F_p(b')$, the required base closeness holds, and the range closeness is automatic.
\end{proof}

\begin{remark}
The condition in Proposition~\ref{prop:right}(ii) is precisely the ARI condition for compact metric spaces: for each $\varepsilon>0$ there is $s:B\to E$ with $\sup_{b\in B}d_B(ps(b),b)<\varepsilon$; compare \cite{Boxer,CIR}. Thus graph approximation of $p^{-1}$ is exactly approximate right invertibility of $p$. A closed surjection has an upper semicontinuous inverse multivalued map. Also
\[
 E\longrightarrow\Gamma_{F_p},\qquad e\longmapsto(p(e),e)
\]
is a homeomorphism. These facts follow directly from compactness and the Hausdorff property.
\end{remark}

The following standard ANR fact is recalled with a proof for completeness.

\begin{lemma}[Homotopy-controlling cover]\label{lem:close}
A compact metric ANR $A$ has a finite open cover $\mathcal A$ such that any two $\mathcal A$-close maps into $A$, with the same domain, are homotopic.
\end{lemma}
\begin{proof}
Embed $A$ as a closed subset of a normed linear space and choose a retraction $r:N\to A$ from an open neighborhood. Compactness gives $\eta>0$ such that the $\eta$-neighborhood of $A$ lies in $N$. Take a finite cover of $A$ by sets of diameter less than $\eta$. For $\mathcal A$-close maps $u,v:Z\to A$, the points $u(z)$ and $v(z)$ lie in one cover member, so $\|u(z)-v(z)\|<\eta$. Every point of their joining segment is therefore within distance $\eta$ of $u(z)\in A$, and the whole segment lies in $N$. The formula
\[
 H(z,t)=r\bigl((1-t)u(z)+tv(z)\bigr)
\]
gives a continuous homotopy, with $H(z,0)=u(z)$ and $H(z,1)=v(z)$ because $r|_A=\id_A$.
\end{proof}

\section{A finite cover detecting contractibility}
Let $A$ be a nonempty compact metric ANR. Denote the south and north points of $\Sigma A$ by $s_-$ and $s_+$, respectively, and the cone point of $C A$ by $v_-$. Away from the identified levels we use the coordinates $[a,t]$. The height $t$ is well-defined on both spaces. Let
\[
 j:A\longrightarrow\Sigma A,\qquad j(a)=[a,1/2],
 \qquad C_+=\{[a,t]:1/2\le t\le1\}.
\]
Thus $C_+$ is the \emph{closed upper half} of $\Sigma A$, a cone on the equator $j(A)$. There is a projection
\[
 \pi:C A\setminus\{v_-\}\longrightarrow A,\qquad \pi([a,t])=a.
\]

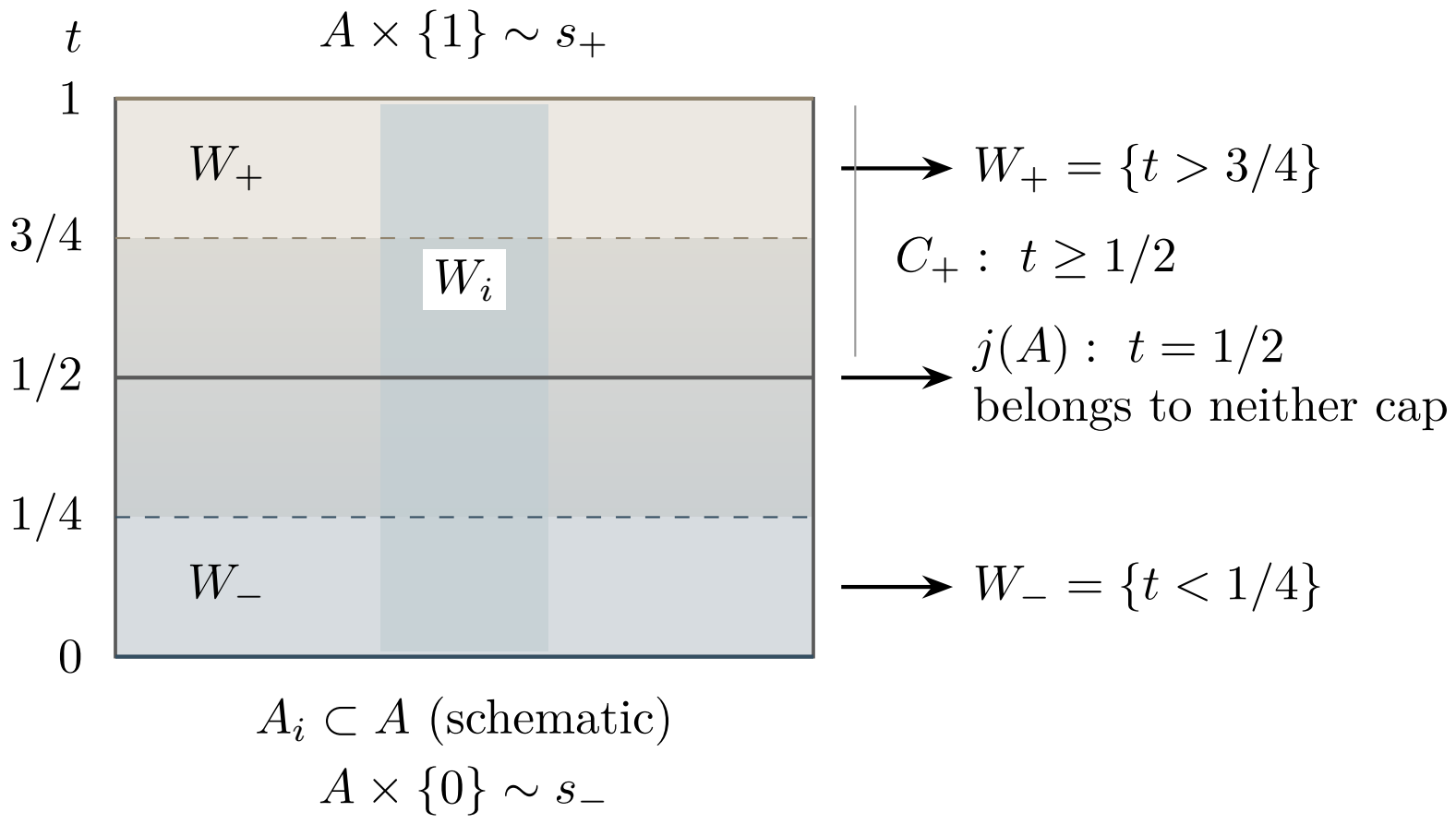
\begin{figure}[H]
\centering
\begin{tikzpicture}[x=1cm,y=1cm,font=\small]
\path[shade,bottom color=low!30,middle color=mid!25,top color=high!35] (0,0) rectangle(5,4);
\fill[low!20] (0,0) rectangle(5,1);
\fill[high!25] (0,3) rectangle(5,4);
\fill[mid!55,opacity=.65] (1.9,.04) rectangle(3.1,3.96);
\draw[outline] (0,0) rectangle(5,4);
\draw[low,thick] (0,0)--(5,0);\draw[high!80!black,thick] (0,4)--(5,4);
\draw[dashed,low] (0,1)--(5,1);\draw[dashed,high!80!black] (0,3)--(5,3);
\draw[black!65,thick] (0,2)--(5,2);
\foreach \y/\lab in {0/0,1/{1/4},2/{1/2},3/{3/4},4/1}{\node[left] at(-.1,\y){$\lab$};}
\node[above] at(-.3,4.2){$t$};
\node at(.8,.5){$W_-$};\node at(.8,3.5){$W_+$};
\node[fill=white,inner sep=2pt] at(2.5,2.7){$W_i$};
\node[below] at(2.5,-.15){$A_i\subset A$ (schematic)};
\node[above] at(2.5,4.15){$A\times\{1\}\sim s_+$};
\node[below] at(2.5,-.65){$A\times\{0\}\sim s_-$};
\draw[maparrow] (5.2,3.5)--(6,3.5) node[right,align=left]{$W_+=\{t>3/4\}$};
\draw[maparrow] (5.2,2)--(6,2) node[right,align=left]{$j(A):\ t=1/2$\\belongs to neither cap};
\draw[maparrow] (5.2,.5)--(6,.5) node[right]{$W_-=\{t<1/4\}$};
\draw[black!40] (5.3,2.15)--(5.3,3.95);
\node[right] at(5.45,2.85){$C_+:\ t\ge1/2$};
\end{tikzpicture}
\caption{Finite-cover obstruction in suspension coordinates. The caps contain the poles; the strips $W_i$ record closeness in $A$. On the equator, only strips witness closeness. The picture is schematic in the horizontal direction.}
\label{fig:cover}
\end{figure}

\begin{theorem}[One-cover contraction theorem]\label{thm:onecover}
Let $A$ be a nonempty compact metric ANR. There is a finite open cover $\mathcal W_A$ of $\Sigma A$ with the following property. If $s:\Sigma A\to C A$ is continuous and $q_As$ is $\mathcal W_A$-close to $\id_{\Sigma A}$, then $A$ is contractible.
\end{theorem}
\begin{proof}
Choose the homotopy-controlling cover $\mathcal A=\{A_1,\ldots,A_m\}$ of $A$ from Lemma~\ref{lem:close}. Define
\begin{align*}
 W_-&=\{t<1/4\}, & W_+&=\{t>3/4\},\\
 W_i&=\{[a,t]:a\in A_i,\ 0<t<1\} &&(1\le i\le m),
\end{align*}
and put $\mathcal W_A=\{W_-,W_+,W_1,\ldots,W_m\}$. The two caps cover the poles, and the strips $W_i$ cover all intermediate levels because the $A_i$ cover $A$. Thus $\mathcal W_A$ is a finite open cover of $\Sigma A$; see Figure~\ref{fig:cover}.

Suppose that $s:\Sigma A\to CA$ is continuous and that $q_As$ and $\id_{\Sigma A}$ are $\mathcal W_A$-close. For each $x\in C_+$, there is a member $W\in\mathcal W_A$ containing both $x$ and $q_As(x)$. No such member can contain the south pole $s_-$: $W_-$ does not meet $C_+$, while $W_+$ and all the strips omit $s_-$. Hence
\[
 q_As(C_+)\subset\Sigma A\setminus\{s_-\}.
\]
Since $q_A^{-1}(s_-)=\{v_-\}$, we have $s(C_+)\subset CA\setminus\{v_-\}$. Therefore the projection $\pi$ can be applied, giving a continuous map
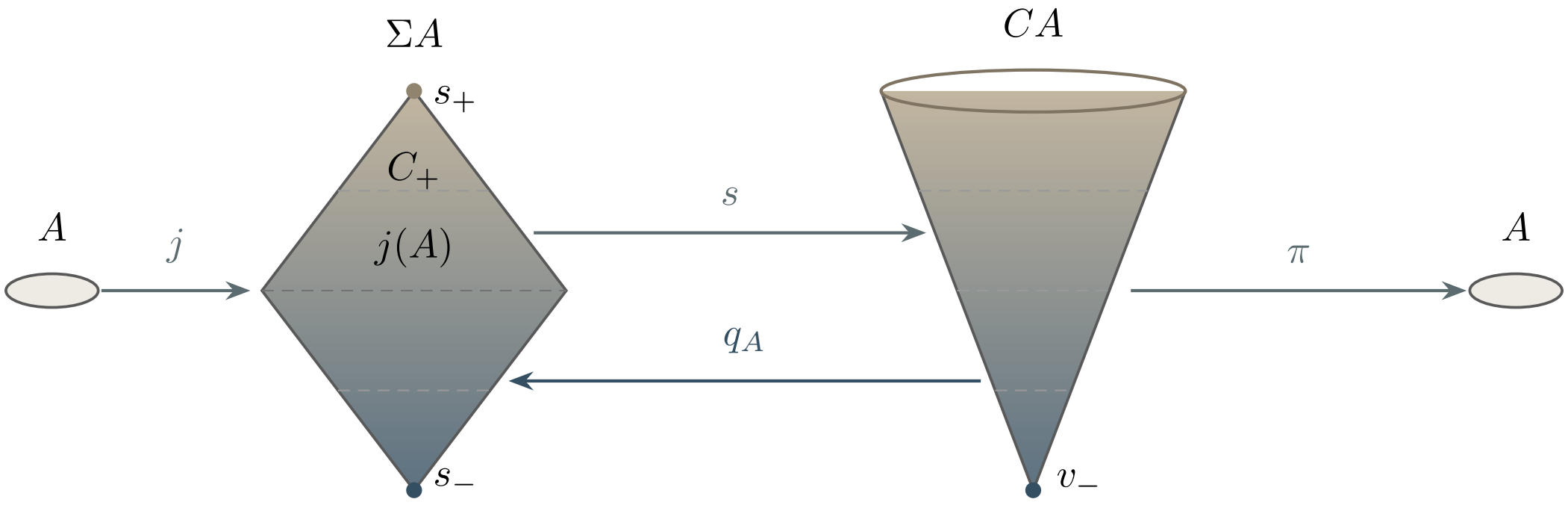
\[
 g=\pi\circ s|_{C_+}:C_+\longrightarrow A.
\]

\begin{figure}[H]
\centering
\begin{tikzpicture}[x=.93cm,y=.93cm,font=\small]
% The geometry and color palette repeat Figure 1.
% All map arrows lie outside the drawn spaces; their vertical levels are distinct.

% Domain A, depicted schematically by the same thin oval as the cone base.
\fill[high!23] (.55,1.90) ellipse (.44 and .16);
\draw[outline] (.55,1.90) ellipse (.44 and .16);
\node[above=4pt] at (.55,2.08) {$A$};

% Suspension, with height profile matching the original cone-collapse figure.
\path[shade,bottom color=low,middle color=mid,top color=high,opacity=.8]
(4,0)--(2.55,1.90)--(4,3.80)--(5.45,1.90)--cycle;
\draw[outline] (4,0)--(2.55,1.90)--(4,3.80)--(5.45,1.90)--cycle;
\foreach \tt in {.25,.75}{
  \pgfmathsetmacro{\yy}{3.8*\tt}
  \pgfmathsetmacro{\rr}{2.9*min(\tt,1-\tt)}
  \draw[black!40,densely dashed] ({4-\rr},\yy)--({4+\rr},\yy);
}
\draw[black!55,densely dashed] (2.55,1.90)--(5.45,1.90);
\fill[high!80!black] (4,3.80) circle (2pt);
\fill[low] (4,0) circle (2pt);
\node[right,inner sep=3pt] at (4.06,3.72) {$s_+$};
\node[right,inner sep=3pt] at (4.06,.08) {$s_-$};
\node at (4,3.04) {$C_+$};
\node[above=2pt] at (4,1.90) {$j(A)$};
\node at (4,4.35) {$\Sigma A$};

% Cone (the orientation, shading, and top ellipse match Figure 1).
\path[shade,bottom color=low,middle color=mid,top color=high,opacity=.8]
(9.90,0)--(8.45,3.80)--(11.35,3.80)--cycle;
\draw[outline] (8.45,3.80)--(9.90,0)--(11.35,3.80);
\draw[high!70!black,thick] (9.90,3.80) ellipse (1.45 and .20);
\foreach \tt in {.25,.5,.75}{
  \pgfmathsetmacro{\yy}{3.8*\tt}
  \pgfmathsetmacro{\rr}{1.45*\tt}
  \draw[black!40,densely dashed] ({9.90-\rr},\yy)--({9.90+\rr},\yy);
}
\fill[low] (9.9,0) circle (2pt);
\node[right,inner sep=3pt] at (10,.07) {$v_-$};
\node[above=3pt] at (9.90,4.06) {$CA$};

% Codomain A of the projection, again shown schematically.
\fill[high!23] (14.50,1.90) ellipse (.44 and .16);
\draw[outline] (14.50,1.90) ellipse (.44 and .16);
\node[above=4pt] at (14.50,2.08) {$A$};

% The four maps have dedicated, parallel or separated routes.
\draw[maparrow,mid!65!black] (1.02,1.90)--node[above=3pt]{$j$}(2.44,1.90);
\draw[maparrow,mid!65!black] (5.14,2.45)--node[above=3pt]{$s$}(8.88,2.45);
\draw[maparrow,low] (9.40,1.04)--node[above=3pt]{$q_A$}(4.90,1.04);
\draw[maparrow,mid!65!black] (10.83,1.90)--node[above=3pt]{$\pi$}(14.03,1.90);

% The composition is given separately, rather than by a diagonal crossing the shapes.
\node[align=center] at (7.65,-.67)
  {$g=\pi\circ s|_{C_+}:C_+\longrightarrow A,
  \qquad g\circ j=\pi\circ s\circ j:A\longrightarrow A.$};
\end{tikzpicture}
\caption{Schematic of the maps in the proof of Theorem~\ref{thm:onecover}: the equator inclusion $j$, the approximate right inverse $s$, the cone collapse $q_A$, and the projection $\pi$. The composition on $C_+$ is $g=\pi\circ s|_{C_+}$.}
\label{fig:onecovermaps}
\end{figure}

We now show explicitly that $g\circ j$ is $\mathcal A$-close to $\id_A$. Fix $a\in A$. By cover closeness, $j(a)=[a,1/2]$ and $q_As(j(a))$ belong to one common member of $\mathcal W_A$. Since $j(a)$ belongs to neither cap, this member must be a strip $W_i$ for some $i$. Thus
\[
 j(a)\in W_i,\qquad q_As(j(a))\in W_i.
\]
The first inclusion gives $a\in A_i$. By the second, for some $b\in A_i$ and $0<t<1$,
\[
 q_As(j(a))=[b,t].
\]
At heights $0<t<1$, the collapse $q_A$ preserves the $A$-coordinate and has singleton fibers. Consequently $s(j(a))=[b,t]$ in $CA$. Applying the projection yields
\[
 g(j(a))=\pi(s(j(a)))=\pi([b,t])=b\in A_i.
\]
Therefore $a$ and $g(j(a))$ lie in the \emph{same} $A_i$ (which may depend on $a$). Lemma~\ref{lem:close} now gives
\[
 g\circ j\simeq\id_A.
\]

On the other hand, $g$ is defined on the entire upper cone $C_+$. Hence
\[
 K(a,u)=g([a,(1+u)/2]),\qquad (a,u)\in A\times[0,1],
\]
is a homotopy from $g\circ j$ to the constant map $a\mapsto g(s_+)$: indeed, $K(a,0)=g(j(a))$, while $K(a,1)=g(s_+)$ is independent of $a$. Thus
\[
 \id_A\simeq g\circ j\simeq\text{constant},
\]
which proves that $A$ is contractible.
\end{proof}

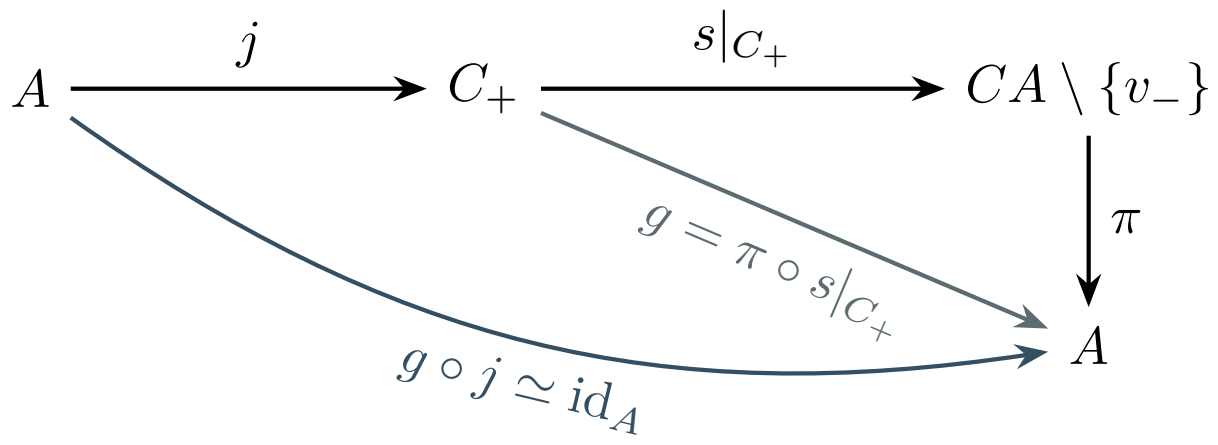
Figure~\ref{fig:contraction} isolates the extension argument in the preceding proof.

\begin{figure}[H]
\centering
\begin{tikzpicture}[font=\small,node distance=1.2cm]
\node (a) at (0,0) {$A$};
\node (c) at (3,0) {$C_+$};
\node (e) at (7,0) {$C A\setminus\{v_-\}$};
\node (b) at (7,-1.7) {$A$};
\draw[maparrow] (a)--node[above]{$j$}(c);
\draw[maparrow] (c)--node[above]{$s|_{C_+}$}(e);
\draw[maparrow] (e)--node[right]{$\pi$}(b);
\draw[maparrow,mid!65!black] (c)--node[below,sloped]{$g=\pi\circ s|_{C_+}$}(b);
\draw[maparrow,low] (a) to[bend right=22] node[below,sloped]{$g\circ j\simeq\id_A$}(b);
\node[align=center,text width=10.8cm] at(3.5,-3.5)
{$K(a,u)=g([a,(1+u)/2])$\\[4pt]
$K(a,0)=g(j(a)),\qquad K(a,1)=g(s_+)\ \text{independent of }a.$\\[4pt]
$\id_A\simeq g\circ j\simeq\text{constant}\quad\Longrightarrow\quad A\text{ is contractible}.$};
\end{tikzpicture}
\caption{The obstruction mechanism. A sufficiently close right inverse gives $g$ on the upper cone. On its equator $g\circ j\simeq\id_A$, while the cone contracts $g\circ j$ to a constant.}
\label{fig:contraction}
\end{figure}

\begin{theorem}[Cone-collapse criterion]\label{thm:criterion}
For a nonempty compact metric ANR $A$, the following are equivalent:
\begin{enumerate}[label=\textup{(\roman*)}]
\item $A$ is contractible;
\item the inverse multivalued map $q_A^{-1}$ is graph-approximable;
\item $q_A$ admits a continuous $\mathcal W_A$-approximate right inverse, for the cover in Theorem~\ref{thm:onecover}.
\end{enumerate}
\end{theorem}
\begin{proof}
Proposition~\ref{prop:right} gives (ii)$\Rightarrow$(iii), and Theorem~\ref{thm:onecover} gives (iii)$\Rightarrow$(i).

Assume (i), and let $H:A\times[0,1]\to A$ satisfy $H(a,0)=a$ and $H(a,1)=a_0$. Given a cover $\mathcal W$ of $\Sigma A$, choose a member containing $s_+$. Compactness of $A$ gives $c\in(0,1)$ such that the whole cap $\{t\ge c\}$ lies in that member. Define
\[
 s_c([a,t])=
 \begin{cases}
 [a,t],&0\le t\le c,\\
 [H(a,(t-c)/(1-c)),t],&c\le t\le1.
 \end{cases}
\]
This formula agrees at $t=c$, is independent of $a$ at both identified endpoints of the domain, and defines a continuous map into $C A$. Below the cap, $q_As_c$ equals the identity. On the cap, both values lie in the chosen member of $\mathcal W$. Proposition~\ref{prop:right} proves (ii).
\end{proof}

\begin{corollary}[An open graph obstruction]\label{cor:open}
If $A$ is noncontractible, the open set
\[
 \mathcal O_A=\bigcup_{W\in\mathcal W_A}W\times q_A^{-1}(W)
 \subset\Sigma A\times C A
\]
contains $\Gamma_{q_A^{-1}}$ but contains the graph of no continuous map $\Sigma A\to C A$. For any compatible metrics there is $\varepsilon_A>0$ such that no continuous graph lies in the $\varepsilon_A$-neighborhood of $\Gamma_{q_A^{-1}}$.
\end{corollary}
\begin{proof}
Membership of $(b,s(b))$ in $\mathcal O_A$ is exactly $\mathcal W_A$-closeness of $b$ and $q_As(b)$. Apply Theorem~\ref{thm:onecover}. The graph is compact and contained in the open set $\mathcal O_A$, so a sufficiently small metric neighborhood of the graph is still contained in $\mathcal O_A$.
\end{proof}

\begin{remark}
The finite strips detect whether a map homotopic to $\id_A$ extends across the upper cone. Such an extension makes $A$ contractible.
\end{remark}

\section{A local obstruction at an exceptional fiber}\label{sec:local}
The cone argument depends on how the exceptional fiber sits in its ambient space. In this section we isolate the local condition needed for the same obstruction: the fiber can be moved off itself inside a neighborhood that retracts onto it. A collar provides this condition and also gives an explicit converse when the fiber is contractible. We then apply the criterion to mapping cylinders and explain why the mere presence of a noncontractible fiber is insufficient.

We pass from the cone to a general quotient with one exceptional fiber. Here $N$ denotes a neighborhood of the fiber, $V=p(N)$ its image, and $\mathcal W$ the resulting cover of the base.

Let $p:E\to B$ be a continuous surjection of compact metric spaces. Fix $b_*\in B$, put $A=p^{-1}(b_*)$, and assume that every other fiber is a singleton. The map $p$ identifies precisely the points of $A$, so $B\cong E/A$. We claim that
\[
 p|_{E\setminus A}:E\setminus A\longrightarrow B\setminus\{b_*\}
\]
is a homeomorphism.

First, this restriction is continuous and injective, since all fibers over $B\setminus\{b_*\}$ are singletons. It is surjective onto that set as well: for any $y\in B$,
\[
 \begin{aligned}
 y\in p(E\setminus A)
 &\iff \text{there is }x\in E\setminus A\text{ with }p(x)=y\\
 &\iff y\ne b_*,
 \end{aligned}
\]
where the last equivalence uses both surjectivity of $p$ and $A=p^{-1}(b_*)$. Thus $p(E\setminus A)=B\setminus\{b_*\}$.

It remains to show that the restriction is closed. Since $E$ is compact and $B$ is Hausdorff, the original map $p$ is closed. Let $S$ be closed in $E\setminus A$; write $S=K\cap(E\setminus A)$ for a closed $K\subset E$. We claim that
\[
 p(K\cap(E\setminus A))=p(K)\cap p(E\setminus A).
\]
The inclusion from left to right always holds. Conversely, if $y\in p(K)\cap p(E\setminus A)$, choose $x\in K$ and $z\in E\setminus A$ with $p(x)=p(z)=y$. Since $y\ne b_*$, also $x\notin A$; injectivity of the restriction now gives $x=z$. Hence $z\in K\cap(E\setminus A)$, proving the reverse inclusion. It follows that
\[
 p(S)=p(K)\cap(B\setminus\{b_*\}),
\]
which is closed relative to $B\setminus\{b_*\}$ because $p(K)$ is closed in $B$. The restriction is therefore a continuous closed bijection, hence a homeomorphism. Denote its continuous inverse by $\lambda$.

\begin{theorem}[Exceptional-fiber obstruction]\label{thm:local}
Let $p:E\to B$ be a continuous surjection between compact metric spaces. Suppose that $b_*\in B$ has fiber $A=p^{-1}(b_*)$, every other fiber is a singleton, and $A$ is a compact ANR. Assume there are an open neighborhood $N$ of $A$ in $E$, a retraction $r:N\to A$, and a homotopy
\[
 h:A\times[0,1]\longrightarrow N,
 \qquad h(a,0)=a,\qquad h(A,1)\cap A=\varnothing.
\]
There is a finite open cover $\mathcal W$ of $B$ such that any continuous $s:B\to E$ with $ps$ and $\id_B$ $\mathcal W$-close forces $A$ to be contractible. Consequently, if $A$ is noncontractible, $p^{-1}$ is not graph-approximable and has a positive graph-approximation gap for any compatible metrics.
\end{theorem}
\begin{proof}
The aim is to construct a cover that forces an approximate right inverse to remain near $A$, while comparing its behavior with the identity on $A$.

Since the only nonsingleton fiber of $p$ is $A$, every set containing $A$ is saturated. In particular,
\[
 p^{-1}(p(N))=N.
\]
The map $p$ is a quotient map, being a continuous surjection from a compact space to a Hausdorff space. Since $N$ is saturated and open, $V=p(N)$ is open in $B$.

Define
\[
 C=p(h(A\times[0,1])),\qquad
 j(a)=p(h(a,1)),\qquad L=j(A).
\]
The set $C$ is compact because $A\times[0,1]$ is compact; $L$ is compact as well, and $L\subset C\subset V$. Moreover, $h(a,1)\notin A=p^{-1}(b_*)$, so $j(a)\ne b_*$ for every $a\in A$. Hence $L\subset V\setminus\{b_*\}$.

By the preceding homeomorphism, $\lambda$ is continuous on $B\setminus\{b_*\}$. Therefore
\[
 \rho=r\circ\lambda:V\setminus\{b_*\}\longrightarrow A
\]
is well-defined and continuous: if $b\in V\setminus\{b_*\}$, then its unique preimage $\lambda(b)$ belongs to $p^{-1}(V)=N$, where $r$ is defined.

Choose the homotopy-controlling finite open cover $\mathcal A=\{A_1,\ldots,A_m\}$ of $A$ from Lemma~\ref{lem:close}, and set
\[
 O_i=\rho^{-1}(A_i),\qquad i=1,\ldots,m.
\]
Each $O_i$ is open in $B$, since $V\setminus\{b_*\}$ is open in $B$. The sets $O_i$ cover $L$, because $\rho(j(a))\in A$ for every $a\in A$.

Now form the finite open cover
\[
 \mathcal W=\{V,B\setminus C\}\wedge
 \{O_1,\ldots,O_m,B\setminus L\},
\]
where $\mathcal P\wedge\mathcal Q$ denotes the nonempty intersections of members of $\mathcal P$ and $\mathcal Q$. The first family covers $B$ because $C\subset V$, and the second covers $B$ because the $O_i$ cover $L$. Compactness of $C$ and $L$ makes the complements open. By construction,
\begin{enumerate}[label=\textup{(\alph*)},leftmargin=3em]
\item every $W\in\mathcal W$ meeting $C$ is contained in $V$;
\item every $W\in\mathcal W$ meeting $L$ is contained in some $O_i$.
\end{enumerate}

Suppose now that $s:B\to E$ is continuous and $ps$ is $\mathcal W$-close to $\id_B$. For $z\in C$, the points $z$ and $ps(z)$ lie in a common $W\in\mathcal W$. Since this $W$ meets $C$, property (a) gives $ps(z)\in V$. Consequently,
\[
 s(z)\in p^{-1}(V)=N \qquad (z\in C).
\]
Thus the formula
\[
 T(a,u)=r\bigl(s(p(h(a,u)))\bigr),\qquad (a,u)\in A\times[0,1],
\]
defines a continuous homotopy in $A$. At $u=0$, since $h(a,0)=a$ and $p(a)=b_*$,
\[
 T(a,0)=r(s(b_*)),
\]
which is independent of $a$. At $u=1$, we have $T(a,1)=r(s(j(a)))$. Hence $r\circ s\circ j$ is nullhomotopic.

We next compare this map with $r\circ h_1$, where $h_1(a)=h(a,1)$. Fix $a\in A$. The points $j(a)$ and $ps(j(a))$ lie in a common $W\in\mathcal W$. Since $j(a)\in L$, property (b) implies that for some index $i$,
\[
 j(a),\ ps(j(a))\in O_i.
\]
Applying $\rho$ gives
\[
 \rho(j(a)),\ \rho(ps(j(a)))\in A_i.
\]
To identify these two points, first note that $j(a)\ne b_*$ and $p(h(a,1))=j(a)$. Uniqueness of the preimage outside $b_*$ therefore gives
\[
 \lambda(j(a))=h(a,1),\qquad
 \rho(j(a))=r(h(a,1)).
\]
Likewise, $ps(j(a))\in O_i\subset B\setminus\{b_*\}$, so
\[
 \lambda(ps(j(a)))=s(j(a)),\qquad
 \rho(ps(j(a)))=r(s(j(a))).
\]
Combining these equalities, for every $a\in A$ there is an $i$ for which
\[
 r(h(a,1)),\ r(s(j(a)))\in A_i.
\]
Thus $r\circ h_1$ and $r\circ s\circ j$ are $\mathcal A$-close and hence homotopic by Lemma~\ref{lem:close}. Moreover, $r(h(a,u))$ is a homotopy from $\id_A$ to $r\circ h_1$, because $r(a)=a$ for $a\in A$. We conclude that
\[
 \id_A\simeq r\circ h_1\simeq r\circ s\circ j
 \simeq\text{constant}.
\]
Therefore $A$ is contractible.

If $A$ is noncontractible, no such approximate right inverse exists. Proposition~\ref{prop:right} then shows that $p^{-1}$ is not graph-approximable. For the positive metric gap, consider the open subset
\[
 \mathcal O=\bigcup_{W\in\mathcal W}W\times p^{-1}(W)
 \quad\subset B\times E.
\]
It contains the compact graph $\Gamma_{p^{-1}}$, since $(b,e)\in\Gamma_{p^{-1}}$ means $p(e)=b$. If the graph of a continuous $s:B\to E$ were contained in $\mathcal O$, then $b$ and $ps(b)$ would be $\mathcal W$-close for every $b$, a contradiction. Finally, compactness of $\Gamma_{p^{-1}}$ gives $\varepsilon>0$ for which its $\varepsilon$-neighborhood lies in $\mathcal O$. No continuous graph can lie in that neighborhood.
\end{proof}

\begin{remark}[The role of the local hypotheses]
The decisive hypothesis is that the fiber moves into its complement within a neighborhood that retracts onto $A$. The homotopy may meet $A$ at intermediate times. This identifies the local condition responsible for the obstruction.
\end{remark}

\begin{corollary}[A criterion between ANRs]\label{cor:localANR}
Under the hypotheses of Theorem~\ref{thm:local}, assume additionally that $E$ and $B$ are compact ANRs. Then $p^{-1}$ is graph-approximable if and only if $A$ is contractible.
\end{corollary}
\begin{proof}
If $p^{-1}$ is graph-approximable, Theorem~\ref{thm:local} implies that $A$ is contractible.

Conversely, assume that $A$ is contractible. The fibers of $p$ consist of $A$ over $b_*$ and singletons over all other points; consequently every value of $p^{-1}$ is compact and contractible. Since $p$ is a closed surjection between compact metric spaces, the inverse multivalued map $p^{-1}$ is upper semicontinuous. Its domain $B$ and range $E$ are compact ANRs by hypothesis. Thus the approximation theorem for upper semicontinuous, compact contractible-valued maps between ANRs applies; see \cite{McLennan} and \cite[Example~4]{Latif}. Therefore $p^{-1}$ is graph-approximable.
\end{proof}

A collar gives the converse directly. Say that $A$ has a \emph{collar in $E$} if there is an embedding
\[
 c:A\times[0,1]\longrightarrow E,\qquad c(a,0)=a,
\]
such that $c(A\times[0,1))$ is open in $E$.

\begin{theorem}[Collared-fiber criterion]\label{thm:collar}
Let $p:E\to B$ be a continuous surjection between compact metric spaces, with precisely one possibly nonsingleton fiber $A=p^{-1}(b_*)$. Suppose that $A$ is a compact ANR and has a collar in $E$. The following are equivalent:
\begin{enumerate}[label=\textup{(\roman*)}]
\item $A$ is contractible;
\item $p^{-1}$ is graph-approximable;
\item $p$ admits a $\mathcal W$-approximate right inverse for the finite cover supplied by Theorem~\ref{thm:local}.
\end{enumerate}
\end{theorem}
\begin{proof}
We first prove that (ii)$\Rightarrow$(iii)$\Rightarrow$(i). By Proposition~\ref{prop:right}, graph-approximability of $p^{-1}$ gives a $\mathcal W$-approximate right inverse for every finite open cover, in particular for the cover from Theorem~\ref{thm:local}.

The collar supplies the local data required there. Indeed, set
\[
 N=c(A\times[0,1)),\qquad
 r(c(a,t))=a,\qquad h(a,u)=c(a,u/2).
\]
The set $N$ is open by the collar hypothesis. The formula for $r$ defines a continuous retraction because $c$ is an embedding, and $h(a,0)=a$ while $h(A,1)=c(A\times\{1/2\})$ is disjoint from $A=c(A\times\{0\})$. Theorem~\ref{thm:local} therefore proves (iii)$\Rightarrow$(i).

It remains to prove (i)$\Rightarrow$(ii). Assume that $A$ is contractible and choose a contraction
\[
 H:A\times[0,1]\longrightarrow A,
 \qquad H(a,0)=a,\quad H(a,1)=a_0.
\]
Let $\mathcal D$ be any finite open cover of $B$, and choose $D_*\in\mathcal D$ with $b_*\in D_*$. Since $p(c(a,0))=b_*$ for all $a\in A$ and $A$ is compact, continuity of $p\circ c$ gives a number $0<\delta<1$ such that
\[
 p(c(A\times[0,\delta]))\subset D_*.
\]
To see why one $\delta$ works for every $a$, note that $(p\circ c)^{-1}(D_*)$ is an open neighborhood of the compact set $A\times\{0\}$ in $A\times[0,1]$; hence it contains $A\times[0,\delta]$ for some $\delta>0$.

Define $\widetilde s:E\to E$ by
\[
 \widetilde s(c(a,t))=c\bigl(H(a,1-t/\delta),t\bigr)
 \quad(0\le t\le\delta),
 \qquad \widetilde s(e)=e\quad(e\notin c(A\times[0,\delta))).
\]
Both formulas are continuous on their respective pieces. At $t=\delta$ the first formula gives $c(H(a,0),\delta)=c(a,\delta)$, which agrees with the second formula. To apply the pasting lemma, observe that $c(A\times[0,\delta])$ is compact and therefore closed in $E$. Also, $c(A\times[0,\delta))$ is open in $E$: it is open within the collar $c(A\times[0,1))$, which is itself open in $E$. Thus $E\setminus c(A\times[0,\delta))$ is closed. These closed sets cover $E$ and the formulas agree on their overlap $c(A\times\{\delta\})$. Hence $\widetilde s$ is continuous.

At the bottom of the collar,
\[
 \widetilde s(c(a,0))=c(H(a,1),0)=c(a_0,0)
\]
is independent of $a$. Therefore $\widetilde s$ is constant on the exceptional fiber $A$. All other fibers of $p$ are singletons, so $\widetilde s$ is constant on every fiber of $p$. Because $p$ is a quotient map, there is a unique continuous $s:B\to E$ with
\[
 s\circ p=\widetilde s.
\]

We check that $ps$ and $\id_B$ are $\mathcal D$-close. If $b=p(e)$ with $e\notin c(A\times[0,\delta))$, then $\widetilde s(e)=e$ and
\[
 ps(b)=p(\widetilde s(e))=p(e)=b.
\]
Otherwise $b=p(c(a,t))$ for some $t<\delta$. Both $b$ and
\[
 ps(b)=p(c(H(a,1-t/\delta),t))
\]
belong to $D_*$ by the choice of $\delta$. Thus the two maps are $\mathcal D$-close at every point of $B$. Since $\mathcal D$ was arbitrary, Proposition~\ref{prop:right} proves graph-approximability of $p^{-1}$.
\end{proof}

\begin{corollary}[Arbitrary mapping cylinders]\label{cor:cylinder}
Let $A$ be a nonempty compact ANR, let $M$ be a compact metric space, and let $f:A\to M$ be continuous. Form
\[
 M_f=(A\times[0,1]\sqcup M)/((a,1)\sim f(a)),
 \qquad B_f=M_f/(A\times\{0\}).
\]
For the collapse $p_f:M_f\to B_f$,
\[
 p_f^{-1}\text{ is graph-approximable}
 \quad\Longleftrightarrow\quad A\text{ is contractible}.
\]
If $A$ is noncontractible, one finite open cover of $B_f$ obstructs approximate right inverses, independently of the choice of $M$ and $f$.
\end{corollary}
\begin{proof}
In the mapping cylinder, the copy of $A$ at $t=0$ is not identified with any point of $M$. The map
\[
 c:A\times[0,1]\longrightarrow M_f,\qquad c(a,t)=[a,t/2],
\]
is therefore an embedding. Its image $c(A\times[0,1))$ is open in $M_f$, since it lies entirely in the cylinder below height $1/2$. Thus $A\times\{0\}$ has a collar. The collapse $p_f$ has exactly one possibly nonsingleton fiber, namely this copy of $A$. Provided the quotient spaces are compact metrizable, Theorem~\ref{thm:collar} gives the claimed equivalence and finite-cover obstruction.

The compact metrizability of these mapping-cylinder and collapse quotients is standard; this includes the cone and suspension obtained when $M$ is a point. We include the verification for completeness. Begin with the compact metric disjoint union
\[
 D=(A\times[0,1])\sqcup M.
\]
The equivalence relation identifying $(a,1)$ with $f(a)$ is closed in $D\times D$: it is the union of the diagonal, the graph of $f$ on the top end, its transpose, and the pairs $((a,1),(a',1))$ with $f(a)=f(a')$. Each set is closed because $A$, $M$ are compact Hausdorff and $f$ is continuous. The quotient $M_f$ is therefore compact Hausdorff. We recall why a Hausdorff quotient $q:X\to Y$ of a compact metric space is metrizable. Let $\mathcal B$ be a countable base of $X$ and let $U$ run through finite unions of members of $\mathcal B$. The sets
\[
 Y\setminus q(X\setminus U)
\]
are open because $q$ is closed. They form a countable base: if $y\in O\subset Y$ with $O$ open, compactness of $q^{-1}(y)$ gives such a $U$ with $q^{-1}(y)\subset U\subset q^{-1}(O)$. The corresponding displayed set contains $y$ and is contained in $O$. Thus $Y$ is compact Hausdorff and second countable, hence metrizable. Applying this to $D\to M_f$ proves the claim for $M_f$. The free end $A\times\{0\}$ is compact and closed in $M_f$. Collapsing it gives another closed equivalence relation, so $B_f$ is also compact metrizable. Theorem~\ref{thm:collar} now applies.
\end{proof}

Taking $M$ to be a point recovers $C A\to\Sigma A$, with the interval coordinate reversed. Taking $M=A$ and $f=\id_A$ gives the collapse of one end of $A\times[0,1]$ onto the vertex of a cone. More generally, the free collar may be attached through any $f$ to any compact metric $M$: the obstruction is independent of that attachment.

\begin{example}[One exceptional fiber is not enough]\label{ex:whisker}
Let $A$ be a connected noncontractible finite polyhedron, choose a vertex $a_0\in A$, and attach an interval at $a_0$ to obtain $E=A\vee[0,1]$. Collapse $A$ to $0$ and map the attached interval identically onto $B=[0,1]$. This surjection has precisely one nonsingleton fiber, namely $A$, yet the inclusion of the interval is an exact section. Its inverse multivalued map is therefore graph-approximable.

The space $E$ retracts onto $A$ by collapsing the attached interval to $a_0$; denote this retraction by $R:E\to A$. Suppose, contrary to the claim, that a homotopy $h:A\times[0,1]\to E$ satisfied $h(a,0)=a$ and $h(A,1)\cap A=\varnothing$. Then $R\circ h$ would be a homotopy in $A$ beginning at $\id_A$. Since $E\setminus A$ lies in the attached interval and $R$ sends the whole interval to $a_0$, its endpoint would be the constant map $a\mapsto a_0$. This would contract $A$, contrary to the choice of $A$. Thus the homotopy hypothesis of Theorem~\ref{thm:local} cannot simply be omitted. The same example can use an integrally acyclic noncontractible $A$.
\end{example}

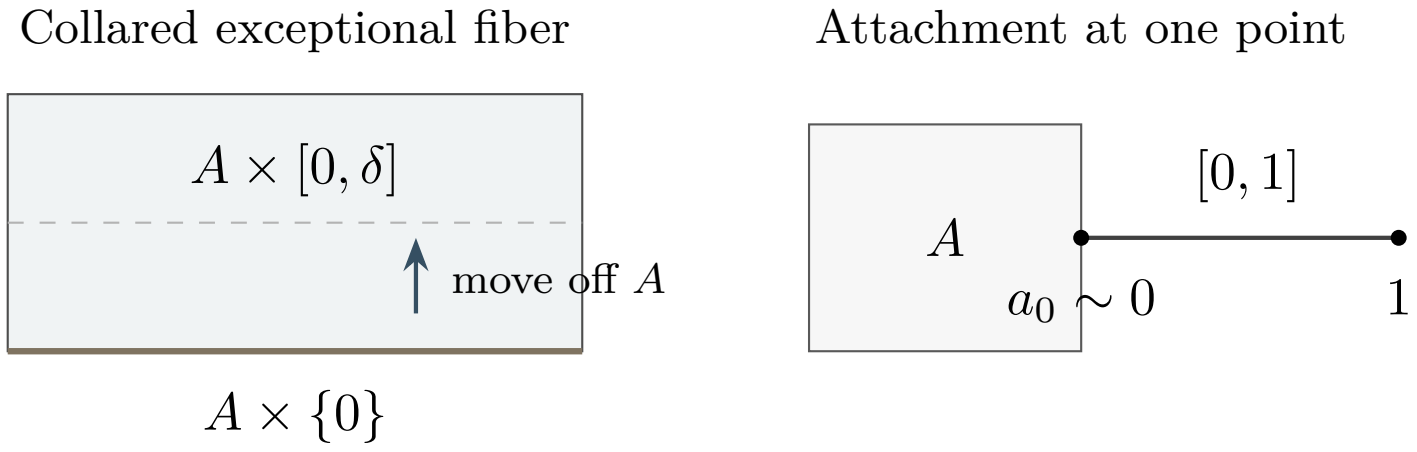
\begin{figure}[H]
\centering
\begin{tikzpicture}[font=\small]
\begin{scope}[shift={(0,0)}]
  \fill[mid!13] (0,0) rectangle (3.8,1.7);
  \draw[black!70] (0,0) rectangle (3.8,1.7);
  \draw[high!70!black,very thick] (0,0)--(3.8,0);
  \draw[black!30,dashed] (0,0.85)--(3.8,0.85);
  \node at (1.9,1.2) {$A\times[0,\delta]$};
  \node[below] at (1.9,-.12) {$A\times\{0\}$};
  \node[above,font=\footnotesize] at (1.9,1.84) {Collared exceptional fiber};
  \draw[maparrow,low] (2.7,.25)--(2.7,.75);
  \node[right,font=\scriptsize] at (2.8,.48) {move off $A$};
\end{scope}
\begin{scope}[shift={(6.2,0)}]
  \draw[black!65,fill=black!3] (-.9,0) rectangle (.9,1.5);
  \node at (0,.75) {$A$};
  \draw[black!75,thick] (.9,.75)--(3,.75);
  \fill (.9,.75) circle(1.5pt);
  \fill (3,.75) circle(1.5pt);
  \node[above] at (2,.85) {$[0,1]$};
  \node[below] at (.9,.6) {$a_0\sim0$};
  \node[below] at (3,.6) {$1$};
  \node[above,font=\footnotesize] at (.9,1.84) {Attachment at one point};
\end{scope}
\end{tikzpicture}
\caption{Two embeddings of the exceptional fiber. A collar supplies a whole family of nearby copies of $A$ (left); a single attached interval admits a section even when $A$ is noncontractible (right). The shaded box denotes the abstract space $A$, not a model of its topology.}
\label{fig:collarwhisker}
\end{figure}

\section{Integral acyclicity with contractible ambient spaces}
We call a nonempty finite polyhedron \emph{integrally acyclic} if its reduced integral homology vanishes in every dimension. For finite polyhedra, singular and \v Cech homology agree; integral acyclicity also implies acyclicity with coefficients in every abelian group, by the universal coefficient theorem.

\begin{lemma}\label{lem:suspension}
If $A$ is a nonempty integrally acyclic finite polyhedron, then $\Sigma A$ is a compact polyhedral absolute retract.
\end{lemma}
\begin{proof}
Since $\widetilde H_0(A;\Z)=0$ and $A$ is a nonempty finite polyhedron, $A$ is path connected. Cover $\Sigma A$ by the open sets $U=\{t<2/3\}$ and $V=\{t>1/3\}$. Both contract to their respective suspension poles, and their intersection is homeomorphic to $A\times(1/3,2/3)$, hence path connected. Van Kampen's theorem therefore gives $\pi_1(\Sigma A)=0$.

The reduced Mayer--Vietoris sequence for this cover, or the suspension isomorphism, gives
\[
 \widetilde H_k(\Sigma A;\Z)\cong\widetilde H_{k-1}(A;\Z)=0
 \qquad(k\ge1).
\]
The suspension is connected, so its reduced zeroth homology also vanishes. If some homotopy group of $\Sigma A$ were nonzero, choose the least such degree $n\ge2$. The Hurewicz theorem would give $\pi_n(\Sigma A)\cong H_n(\Sigma A;\Z)=0$, a contradiction. All homotopy groups therefore vanish. The map from $\Sigma A$ to a point is a weak homotopy equivalence of CW complexes, so Whitehead's theorem makes it a homotopy equivalence. Hence $\Sigma A$ is contractible.

Finally, the suspension of a finite polyhedron is a finite polyhedron, and thus a compact metric ANR. A contractible metric ANR is an AR. These standard homotopy and homology facts may be found in \cite{Hatcher}.
\end{proof}

\begin{theorem}[One exceptional acyclic value]\label{thm:AR}
Let $A$ be an integrally acyclic noncontractible finite polyhedron, let $B=\Sigma A$, $E=C A$, and put $F(b)=q_A^{-1}(b)$. Then:
\begin{enumerate}[label=\textup{(\roman*)}]
\item $B$, $E$, and $\Gamma_F$ are compact contractible polyhedra and metric absolute retracts;
\item $F$ is upper semicontinuous and every value is acyclic with integral coefficients, and hence with coefficients in every abelian group;
\item $F(b)$ is a singleton for $b\ne s_+$, and $F(s_+)$ is homeomorphic to $A$;
\item $F$ is not graph-approximable; in fact it has the finite-cover and positive-scale obstructions of Corollary~\ref{cor:open}.
\end{enumerate}
\end{theorem}
\begin{proof}
The cone $E$ is a contractible finite polyhedron. Lemma~\ref{lem:suspension} applies to $B$, and the graph is homeomorphic to $E$ by the graph homeomorphism after Proposition~\ref{prop:right}. The map $q_A$ is a continuous surjection from a compact space to a Hausdorff space, hence closed, so $F$ is upper semicontinuous. Its fibers have the stated form. Theorem~\ref{thm:criterion} and Corollary~\ref{cor:open} give (iv).
\end{proof}

\begin{example}[A three-dimensional example]\label{ex:three}
Lutz and Ziegler \cite{LZ} give a finite two-dimensional integrally acyclic noncontractible polyhedron with 23 vertices, realized in $\R^4$. Taking this as $A$ in Theorem~\ref{thm:AR} makes $B$, $E$, and $\Gamma_F$ three-dimensional. The cited complex supplies the exceptional value; the proof of nonapproximability is Theorem~\ref{thm:onecover}.
\end{example}

\begin{example}[A manifold as the exceptional value]
Let $M$ be the Poincar\'e homology three-sphere and remove the interior of a small embedded closed three-ball. The resulting compact manifold $A$ is integrally acyclic, by Mayer--Vietoris, and has $\pi_1(A)\cong\pi_1(M)\ne1$, by van Kampen. It is therefore noncontractible. Theorem~\ref{thm:AR} now gives four-dimensional domain, range, and graph, with a compact three-manifold as the unique exceptional value.
\end{example}

\begin{corollary}\label{cor:homotopyequivalence}
A surjective homotopy equivalence between compact polyhedral absolute retracts can have integrally acyclic fibers and still fail to admit approximate right inverses at a fixed finite-cover scale.
\end{corollary}
\begin{proof}
Use $q_A$ from Theorem~\ref{thm:AR}. Every map between nonempty contractible spaces is a homotopy equivalence, while Theorem~\ref{thm:onecover} rules out the stated approximate right inverse.
\end{proof}

In these examples all reduced homology groups of the domain, range, graph, and values vanish. The obstruction is detected by the finite cover and the homotopy of the exceptional fiber.

\section{Self-maps and a Euclidean-ball consequence}
We now turn the map between two different spaces into a self-map, while retaining acyclicity and failure of graph approximation. The wedge construction preserves a single nonsingleton value and gives exactly one fixed point. A retraction argument then transfers nonapproximability to a Euclidean ball. Thus a unique fixed point can coexist with failure of arbitrarily fine graph approximations.

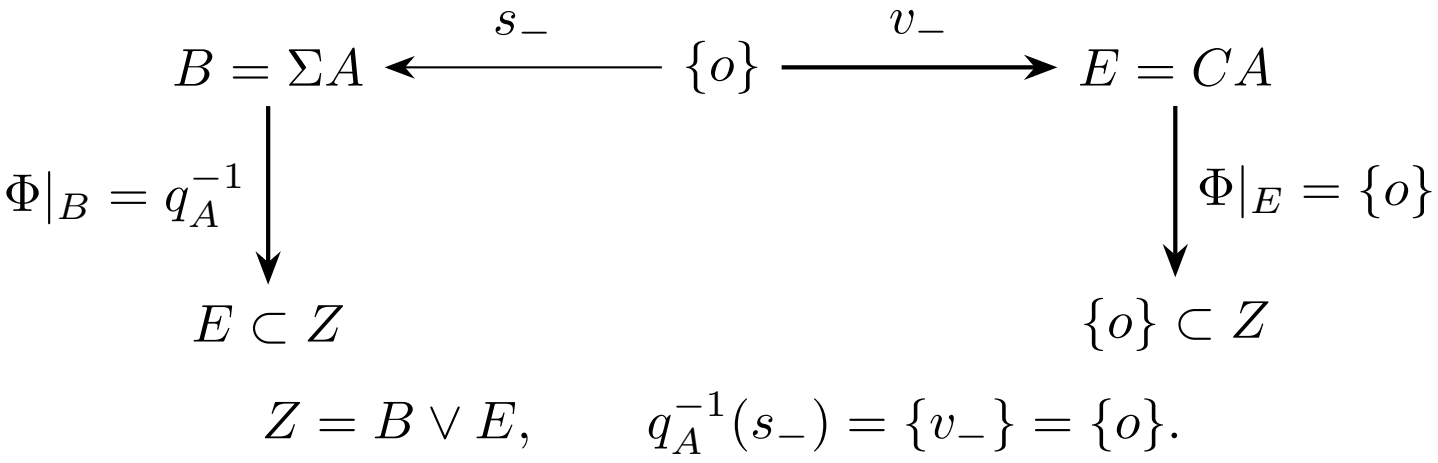
\begin{figure}[!htbp]
\centering
\begin{tikzpicture}[font=\small]
\node (b) at (0,0) {$B=\Sigma A$};
\node (o) at (3,0) {$\{o\}$};
\node (e) at (6,0) {$E=CA$};
\draw[{Stealth[length=2mm]}-] (b)--node[above]{$s_-$}(o);
\draw[maparrow] (o)--node[above]{$v_-$}(e);
\node (eb) at (0,-1.7) {$E\subset Z$};
\node (oe) at (6,-1.7) {$\{o\}\subset Z$};
\draw[maparrow] (b)--node[left]{$\Phi|_B=q_A^{-1}$}(eb);
\draw[maparrow] (e)--node[right]{$\Phi|_E=\{o\}$}(oe);
\node at (3,-2.35) {$Z=B\vee E,\qquad q_A^{-1}(s_-)=\{v_-\}=\{o\}.$};
\end{tikzpicture}
\caption{The wedge identifies $s_-$ with $v_-$. The vertical arrows specify the restrictions of the multivalued map $\Phi$; they agree at the common point $o$.}
\label{fig:selfmap}
\end{figure}
\FloatBarrier

\begin{theorem}[A self-map with one exceptional value]\label{thm:self}
There is a three-dimensional compact polyhedral AR $Z$ and an upper semicontinuous $\Phi:Z\multimap Z$ such that:
\begin{enumerate}[label=\textup{(\roman*)}]
\item all values are integrally acyclic, and exactly one value is nonsingleton;
\item $\Gamma_\Phi$ is a compact contractible polyhedron and an AR;
\item $\Phi$ is not graph-approximable;
\item $\Fix(\Phi)$ is a singleton.
\end{enumerate}
\end{theorem}
\begin{proof}
Use the two-dimensional $A$ in Example~\ref{ex:three}. Form the wedge
\[
 Z=B\vee E
\]
by identifying $s_-\in B$ with $v_-\in E$; denote the common point by $o$. Define
\[
 \Phi(z)=
 \begin{cases}
 q_A^{-1}(z)\subset E,&z\in B,\\
 \{o\},&z\in E.
 \end{cases}
\]
The definitions agree at $o$. The graph is the union of two compact pieces: the inverse graph of $q_A$ over $B$, homeomorphic to $E$, and $E\times\{o\}$ over $E$, also homeomorphic to $E$. They meet only at $(o,o)$. Thus the graph is homeomorphic to $E\vee E$, a contractible finite polyhedron. In particular it is closed, proving upper semicontinuity. The space $Z=B\vee E$ is likewise a contractible finite polyhedron. The dimension and value assertions follow.

Suppose that $\Phi$ admits arbitrarily fine graph approximations. Choose a metric $d_Z$ on $Z$ and use its restrictions on $B$ and $E$. Let $r_E:Z\to E$ collapse $B$ to $o$ and fix $E$. We show that any sufficiently fine graph approximation $g:Z\to Z$ gives an approximation $h=r_E\circ g|_B:B\to E$ of $F=q_A^{-1}$.

Fix $\varepsilon>0$. By uniform continuity of $r_E$, choose $\delta_0>0$ such that
\[
 d_Z(z,z')<\delta_0\quad\Longrightarrow\quad
 d_E(r_E(z),r_E(z'))<\varepsilon.
\]
The compact sets $K=\{b\in B:d_B(b,o)\ge\varepsilon\}$ and $E$ are disjoint. If $K$ is nonempty, put $\eta=\dist_Z(K,E)>0$; otherwise choose any $\eta>0$. Take
\[
 0<\delta<\min\{\varepsilon,\delta_0,\eta\}
\]
and let $g$ satisfy $\Gamma_g\subset N_\delta(\Gamma_\Phi)$. For each $b\in B$, choose $x\in Z$ and $y\in\Phi(x)$ with
\[
 d_Z(b,x)<\delta,\qquad d_Z(g(b),y)<\delta.
\]
If $x\in B$, then $y\in F(x)\subset E$. Since $r_E(y)=y$,
\[
 d_B(b,x)<\varepsilon,\qquad d_E(h(b),y)<\varepsilon,
\]
so $(x,y)\in\Gamma_F$ witnesses the required approximation. If $x\in E$, then $y=o$. As $d_Z(b,E)<\eta$, the definition of $\eta$ gives $d_B(b,o)<\varepsilon$, and uniform continuity gives $d_E(h(b),o)<\varepsilon$. The point $(o,o)\in\Gamma_F$ now witnesses the approximation. Hence $\Gamma_h\subset N_\varepsilon(\Gamma_F)$, contradicting Theorem~\ref{thm:criterion}.

Finally, for $z\in B\setminus\{o\}$ the value is contained in the other wedge summand, and for $z\in E$ the value is $\{o\}$. Hence $\Fix(\Phi)=\{o\}$.
\end{proof}

\begin{lemma}[Retraction transfer]\label{lem:transfer}
Let $Z$ be a retract of a compact metric space $D$, with inclusion $i$ and retraction $r$. For an upper semicontinuous compact-valued $\Phi:Z\multimap Z$, define $\Psi=i\Phi r:D\multimap D$. If $\Psi$ is graph-approximable, then $\Phi$ is graph-approximable.
\end{lemma}
\begin{proof}
Choose compatible metrics on $D$ and $Z$, and fix $\varepsilon>0$. Since $r:D\to Z$ is uniformly continuous, there exists $\delta>0$ such that
\[
 d_D(x,x')<\delta\ \Longrightarrow\ d_Z(r(x),r(x'))<\varepsilon.
\]
Assume that $\Psi$ is graph-approximable and choose a continuous $g:D\to D$ whose graph lies in the $\delta$-neighborhood of $\Gamma_\Psi$. Put $h=r\circ g\circ i:Z\to Z$.
For each $z\in Z$, there are $x'\in D$ and $y'\in\Phi(r(x'))$ such that
\[
 d_D(i(z),x')<\delta,\qquad d_D(g(i(z)),i(y'))<\delta.
\]
Apply $r$ to both pairs and use $r\circ i=\id_Z$. This gives
\[
 d_Z(z,r(x'))<\varepsilon,\qquad d_Z(h(z),y')<\varepsilon.
\]
Since $(r(x'),y')\in\Gamma_\Phi$, these inequalities show that $\Gamma_h\subset N_\varepsilon(\Gamma_\Phi)$. As $\varepsilon$ was arbitrary, $\Phi$ is graph-approximable.
\end{proof}

\begin{corollary}[A ball self-map]\label{cor:ball}
There is an upper semicontinuous $\Psi:B^7\multimap B^7$ with nonempty compact integrally acyclic values which is not graph-approximable and has exactly one fixed point.
\end{corollary}
\begin{proof}
The finite three-dimensional polyhedron $Z$ of Theorem~\ref{thm:self} embeds in $\R^7$: place its vertices in general position and extend linearly over its simplices. After scaling, embed it in $B^7$. Since $Z$ is a metric AR, it is a retract of $B^7$. Apply Lemma~\ref{lem:transfer} to $\Psi=i\Phi r$. Its values are copies of the values of $\Phi$, so are integrally acyclic. Any fixed point belongs to $i(Z)$, and the retraction identity identifies its fixed points with those of $\Phi$.
\end{proof}

\begin{remark}
The polyhedral self-map in Theorem~\ref{thm:self} has one exceptional value and a contractible graph. Retraction transfer gives the ball self-map, preserving acyclicity, nonapproximability, and the unique fixed point.
\end{remark}

\section{Concluding remarks}
The cone-collapse criterion gives an explicit finite-cover obstruction to graph approximation of acyclic multivalued maps. It yields three-dimensional compact polyhedral AR examples, self-maps with one fixed point, and an equivalence for collared exceptional fibers and mapping cylinders. Example~\ref{ex:whisker} shows that the embedding of an exceptional fiber matters: a noncontractible fiber need not obstruct graph approximation.

\medskip
\noindent\textbf{AI disclosure.} The author used ChatGPT (OpenAI) to help develop the construction and proofs, search the literature, draft and revise the manuscript, and prepare TikZ diagrams. The author reviewed and edited the content and takes full responsibility for the article.

\end{document}